\documentclass[12pt,a4paper]{amsart}
\usepackage[T1]{fontenc}
\usepackage{lmodern}
\usepackage[margin=26mm,heightrounded]{geometry}

\usepackage{amssymb}
\usepackage{graphicx}
\usepackage{booktabs}
\usepackage{float}
\usepackage{tikz}
\usetikzlibrary{positioning}
\usepackage[expansion=false]{microtype}
\usepackage[hidelinks]{hyperref}

\numberwithin{equation}{section}

\newtheorem{theorem}{Theorem}[section]
\newtheorem{lemma}[theorem]{Lemma}
\newtheorem{proposition}[theorem]{Proposition}
\newtheorem{corollary}[theorem]{Corollary}

\theoremstyle{definition}
\newtheorem{example}[theorem]{Example}

\DeclareMathOperator{\rank}{rank}
\newcommand{\F}{\mathbb{F}}
\newcommand{\doi}[1]{\href{https://doi.org/#1}{\nolinkurl{#1}}}

\hypersetup{
    pdftitle={A Complete Three-Way Classification of Twist Polynomials of Binary Delta-Matroids},
    pdfauthor={Zixia Lin; Qingying Deng},
    pdfkeywords={Binary delta-matroid, ribbon graph, twist polynomial, partial dual, symmetric binary matrix, interpolation}
}

\usepackage{algorithm}
\usepackage{algpseudocode}
\usepackage{caption}

\algrenewcommand\alglinenumber[1]{%
    \footnotesize\bfseries
    \ifnum#1<10 0\fi#1:
}

\newenvironment{breakablealgorithm}
{
    \par\addvspace{\topsep}
    \noindent\rule{\linewidth}{0.8pt}\par
}
{
    \par\noindent\rule{\linewidth}{0.8pt}\par
    \addvspace{\topsep}
}

\makeatletter

\def\@settitle{%
  \begin{center}%
    \baselineskip14\p@\relax
    \bfseries
    \@title
  \end{center}%
}

\def\@setauthors{%
  \begingroup
  \trivlist
  \centering\footnotesize \@topsep30\p@\relax
  \advance\@topsep by -\baselineskip
  \item\relax
  \author@andify\authors
  \def\\{\protect\linebreak}%
  \authors
  \endtrivlist
  \endgroup
}

\makeatother

\title{A Complete Three-Way Classification of Twist Polynomials of Binary Delta-Matroids}

\author{Qingying Deng, Zixia Lin\textsuperscript{1}}

\thanks{\textsuperscript{1} Corresponding author.}

\dedicatory{\normalfont
School of Mathematics and Computational Science, Xiangtan University, PR China\\
Email: \texttt{qingying@xtu.edu.cn;13025580327@163.com}
}

\begin{document}
\pagestyle{plain}

\begin{abstract}
Gross, Mansour and Tucker introduced the partial-dual polynomial of a
ribbon graph and asked under what conditions it is even, odd, or both
even- and odd-interpolating. Zhao and Yan established a three-way classification of twist
polynomials of binary delta-matroids. In this paper, we give a
necessary and sufficient matrix criterion for determining which
of the three cases occurs. We prove that the twist polynomial
has exponents of a single parity if and only if every connected
block of a symmetric binary representing matrix with a nonzero
diagonal entry is involutory. In this case, its parity is
determined by the orders of these blocks. Otherwise, both even
and odd parity supports are interpolating.

\end{abstract}

\maketitle

\section{Introduction}

Twist polynomials of delta-matroids extend partial-dual polynomials
of ribbon graphs. For a delta-matroid \(D\), the twist polynomial
\(\partial_{w_D}(z)\) records the widths of all twists \(D*A\), where
\(A\) ranges over the subsets of the ground set. Gross, Mansour, and
Tucker introduced the partial-dual polynomial for ribbon graphs and
asked when it is even-interpolating, odd-interpolating, or has both
parity supports interpolating~\cite[Definition~3.1, Proposition~3.1(d),
and Research Problem~3.1]{GMT2020}. Via ribbon-graphic
delta-matroids, this question is naturally part of the broader theory
of twist polynomials.

Zhao and Yan proved a general trichotomy: the twist polynomial of
every binary delta-matroid is either even, odd, or both
even-interpolating and odd-interpolating~\cite[Theorem~4]{ZY2026}.
They also established the corresponding result for partial-dual
polynomials of ribbon graphs~\cite[Theorem~5]{ZY2026}. Thus, for
binary delta-matroids, the interpolation alternatives are already
known. The remaining classification question is to determine, from
a representation of the delta-matroid, exactly which alternative
occurs.

Several earlier results provide the matrix and graph-theoretic
framework for this question. Yan and Jin determined the
partial-dual polynomial of a bouquet from its signed intersection
graph and characterized the monomial case
~\cite[Theorems~4.1 and~6.5]{YJ2022}; they also classified
monomial twist polynomials of binary delta-matroids
~\cite[main theorem]{YJMonomials2026}. Cheng established a
complementary-rank formula for orientable bouquets and extended
it to simple graphs~\cite[Theorem~1.1 and Definition~3.2]{Cheng2025}.
Deng, Jin, and Yan obtained a rank formula for arbitrary bouquets
and extended the matrix formulation to square matrices over
arbitrary fields~\cite[Theorem~8(2) and Definition~9]{DJY2026}.
They also posed a parity-interpolation problem for matrix
partial-twuality polynomials~\cite[Problem~38]{DJY2026}.
Our result gives a necessary and sufficient parity criterion in
the symmetric binary matrix setting and transfers it to all binary
delta-matroids.

Our main result answers this question using symmetric binary matrix
representations. Every binary delta-matroid \(D\) can be written,
after identifying its ground set, in the form
\[
  D=D(C)*S,
\]
where \(C\) is a symmetric matrix over \(\F_2\) and \(S\) is a subset
of the ground set. For a symmetric binary matrix \(C\), let \(H(C)\)
be the simple graph whose edges are the nonzero off-diagonal entries
of \(C\). Let \(C_1,\ldots,C_s\) be the principal blocks induced by
the connected components of \(H(C)\). We prove that
\(\partial_{w_D}(z)\) has exponents of a single parity if and only if
every \(C_i\) with at least one nonzero diagonal entry satisfies
\[
  C_i^2=I.
\]
If this condition holds, all exponents have the parity of
\[
  m=\sum_{i:\,\operatorname{diag}(C_i)\text{ is nonzero}} |E_i|.
\]
If it fails for at least one such block, both even and odd exponents
occur; Zhao and Yan's theorem then implies that both parity supports
are interpolating. Since the twist polynomial is invariant under
twisting, this criterion applies to any matrix representation
\(D=D(C)*S\), not only to normal binary delta-matroids.

The proof first establishes the criterion for a connected block of a
symmetric binary matrix. The key step is to use single-index
principal pivot transforms to make each diagonal entry nonzero while
preserving the kernel under the single-parity hypothesis. Comparing
the resulting matrix with its inverse forces the matrix to be
involutory. A direct-sum argument then gives the general matrix
criterion, and twisting invariance transfers it to every binary
delta-matroid. In particular, the result applies to binary
delta-matroids that are not ribbon-graphic; the bouquet setting is
recovered as a geometric special case.

For ribbon graphs, the twist polynomial of the associated
ribbon-graphic delta-matroid is the partial-dual polynomial. For a
bouquet, the representing matrix is its binary intersection matrix.
We use these correspondences to retain several concrete applications:
an integrated bouquet/chord-diagram/matrix example, the all-twisted
complete-bipartite family, and the all-twisted case of order six.

The paper is organized as follows. Section~2 recalls binary
delta-matroids, matrix representations, and the ribbon-graph
specialization. Section~3 proves the matrix parity criterion.
Section~4 states the resulting classification for arbitrary binary
delta-matroids and develops the algorithmic and ribbon-graph
applications.
\section{Preliminaries}

\subsection{Ribbon graphs, bouquets, and intersection matrices}

A \emph{ribbon graph} is a surface with boundary built from vertex discs and edge bands with pairwise disjoint interiors.
Each band attaches along two arcs in the boundaries of the vertex discs, and all attachment arcs are pairwise disjoint.
For a ribbon graph \(G\), write \(v(G)\), \(e(G)\), \(f(G)\), and \(k(G)\) for the numbers of vertices, edges, boundary components, and connected components, respectively.

The \emph{Euler genus} of the closed surface obtained by capping the boundary components is
\[
  \gamma(G)=2k(G)-v(G)+e(G)-f(G).
\]
For \(A\subseteq E(G)\), let \(G^A\) denote the partial dual with respect to \(A\).
Its vertex boundaries are the boundary components of the spanning ribbon subgraph \((V(G),A)\).
The edge bands are attached to the new vertices according to the markings on these boundaries~\cite[Definition~1.4]{Chmutov2009}.
The \emph{partial-dual polynomial} has one term for each edge subset~\cite[Definition~3.1]{GMT2020}
\[
  \partial_{\varepsilon_G}(z)=\sum_{A\subseteq E(G)} z^{\gamma(G^A)}.
\]

A \emph{bouquet} is a ribbon graph with exactly one vertex.
A loop is \emph{twisted} if its band together with the vertex disc forms a M\"obius band, and \emph{untwisted} if it forms an annulus.
A bouquet is \emph{all-twisted} if every loop is twisted.
Two loops \emph{interlace} if their four ends alternate around the vertex boundary.
The \emph{intersection matrix} \(C\) of a bouquet \(B\) with edge set \(E\) is the symmetric matrix over the two-element field \(\F_2\), indexed by \(E\), with \(C_{ii}=1\) for twisted loops and \(C_{ij}=1\) for interlaced pairs \(i\ne j\), and with all remaining entries zero~\cite[Section~5.7]{CMNR2019}.
For any symmetric binary matrix \(C\) indexed by \(E\), the \emph{interlacement graph} \(H(C)\) is the simple graph on \(E\) whose adjacency is given by the off-diagonal entries of \(C\).
For a bouquet, the \emph{signed intersection graph} is \(H(C)\) with a negative sign at each twisted loop and a positive sign at each untwisted loop~\cite[Section~2]{YJ2022}.

A \emph{circle graph} is the intersection graph of chords with distinct endpoints on a circle~\cite[Introduction]{PR2026}.
The cyclic list of edge labels around the vertex boundary is a \emph{double-occurrence word}, in which each label appears twice.
Joining the two occurrences of each label by a chord represents \(H(C)\).
Conversely, attach one band at each pair of chord endpoints, with twisting prescribed by the diagonal of \(C\).
Thus \(C\) is the intersection matrix of a bouquet exactly when \(H(C)\) is a circle graph.
The matrix results below apply to every symmetric binary matrix.

\subsection{Binary delta-matroids and symmetric matrix representations}

A set system \(D=(E,\mathcal F)\), with \(E\) finite and
\(\varnothing\ne\mathcal F\subseteq 2^E\), is a \emph{delta-matroid}
if it satisfies the symmetric exchange axiom: for all
\(X,Y\in\mathcal F\) and \(u\in X\triangle Y\), there is
\(v\in X\triangle Y\), possibly \(v=u\), such that
\(X\triangle\{u,v\}\in\mathcal F\). The members of \(\mathcal F\)
are the \emph{feasible sets}. A delta-matroid is \emph{normal} if
\(\varnothing\in\mathcal F\)~\cite[Section~2.1]{YJTwist2022}.

For \(A\subseteq E\), the twist of \(D\) by \(A\) is
\[
  D*A=\bigl(E,\{A\triangle X:X\in\mathcal F\}\bigr).
\]
The \emph{width} of \(D\) is
\[
  w(D)=\max_{X\in\mathcal F}|X|-\min_{X\in\mathcal F}|X|.
\]
Following Yan and Jin~\cite[Definition~3]{YJTwist2022}, its
\emph{twist polynomial} is
\[
  \partial_{w_D}(z)=\sum_{A\subseteq E}z^{w(D*A)}.
\]
Twisting preserves the delta-matroid property, and the twist
polynomial is invariant under twisting:
\begin{equation}\label{eq:twist-invariance}
  \partial_{w_{D*S}}(z)
  =\sum_{A\subseteq E}z^{w((D*S)*A)}
  =\sum_{A\subseteq E}z^{w(D*(S\triangle A))}
  =\partial_{w_D}(z).
\end{equation}
The last equality follows because \(A\mapsto S\triangle A\) is a
bijection on \(2^E\); see also~\cite[Proposition~7(2)]{YJTwist2022}.

All matrix operations, ranks, and kernels below are over \(\F_2\).
For a symmetric binary matrix \(C\) indexed by \(E\), let \(C[A]\)
denote the principal submatrix indexed by \(A\), and let
\(\nu(C[A])=|A|-\rank C[A]\) denote its nullity. The empty
principal submatrix is nonsingular by convention. The set system
\[
  D(C)=\bigl(E,\{F\subseteq E:C[F]\text{ is nonsingular}\}\bigr)
\]
is a normal delta-matroid~\cite{BD1991}. A delta-matroid is
\emph{binary} if it has a twist that is isomorphic to \(D(C)\) for
some symmetric binary matrix \(C\)~\cite{BD1991}. Thus, after
identifying the ground set, every binary delta-matroid has a
representation
\[
  D=D(C)*S
\]
for a symmetric binary matrix \(C\) and a subset \(S\subseteq E\).
If \(D\) is normal and binary, one may take \(S=\varnothing\);
moreover, the representing matrix is uniquely determined by \(D\)
when the ground-set labels are fixed~\cite{BD1991}; see
also~\cite[Section~5.7 and Lemma~5.40]{CMNR2019}.

Write \(n=|E|\) and \(A^c=E\setminus A\). The minimum feasible-set
size in \(D(C)*A\) is the minimum of \(|A\triangle F|\) over
feasible sets \(F\) of \(D(C)\). Brijder and Hoogeboom's
distance--nullity theorem gives this minimum as \(\nu(C[A])\)
~\cite[Theorem~6.2]{BH2013}. The maximum is
\(n-\nu(C[A^c])\), since
\(|A\triangle F|+|A^c\triangle F|=n\). Subtracting gives the
complementary rank formula
\begin{equation}\label{eq:rank}
  \begin{split}
    w_C(A):=w(D(C)*A)
      &=n-\nu(C[A])-\nu(C[A^c])\\
      &=\rank C[A]+\rank C[A^c].
  \end{split}
\end{equation}
Define
\[
  P_C(z)=\sum_{A\subseteq E}z^{w_C(A)}
        =\sum_{A\subseteq E}
          z^{\rank C[A]+\rank C[A^c]}.
\]
Then \(P_C(z)=\partial_{w_{D(C)}}(z)\), and by
\eqref{eq:twist-invariance},
\begin{equation}\label{eq:representation-polynomial}
  \partial_{w_D}(z)=P_C(z)
  \qquad\text{whenever }D=D(C)*S.
\end{equation}
Thus the polynomial of a binary delta-matroid can be computed from
any one of its symmetric binary matrix representations. The width
decomposition for normal delta-matroids is also given
in~\cite[Lemma~17]{YJTwist2022}.

For later use, if \(C\) is permuted simultaneously in its rows and
columns into block-diagonal form \(C=C_1\oplus\cdots\oplus C_s\),
then the rank formula shows that
\begin{equation*}
P_C(z)=\prod_{i=1}^{s}P_{C_i}(z).
\end{equation*}
This is also the multiplicativity of the twist polynomial under
direct sums~\cite[Proposition~7(3)]{YJTwist2022}.

\subsection{Ribbon-graphic delta-matroids}

For a ribbon graph \(G\), its \emph{ribbon-graphic delta-matroid}
\(D(G)\) has ground set \(E(G)\) and feasible sets given by the
edge sets of spanning quasi-trees~\cite[Definition~4.6]{CMNR2019}.
A spanning quasi-tree contains all vertices of \(G\) and restricts
to a connected ribbon subgraph with exactly one boundary component
in each connected component of \(G\)~\cite[Section~3.3]{CMNR2019}.
The delta-matroid \(D(G)\) is binary and satisfies
\begin{equation}\label{eq:graph-twist}
  D(G^A)=D(G)*A,\qquad \gamma(G)=w(D(G))
\end{equation}
by~\cite[Theorem~5.1, Proposition~5.3(3), and Theorem~5.44]{CMNR2019}.
Consequently,
\[
  \partial_{\varepsilon_G}(z)=\partial_{w_{D(G)}}(z),
\]
as recorded by Yan and Jin~\cite[Lemma~10]{YJTwist2022}.

For a bouquet \(B\) with intersection matrix \(C\), the
representation in~\cite[Section~5.7, following Theorem~5.44]
{CMNR2019} gives \(D(B)=D(C)\). Therefore
\[
  \partial_{\varepsilon_B}(z)=\partial_{w_{D(B)}}(z)=P_C(z).
\]
Thus the matrix criterion below specializes to the partial-dual
polynomial of every bouquet. More generally, because every
ribbon-graphic delta-matroid is binary, the binary
delta-matroid criterion applies to every ribbon graph after a
symmetric binary representation of \(D(G)\) is chosen.
\subsection{Parity supports and interpolation}

Let \(P(z)=\sum_j a_jz^j\) be a nonzero polynomial, and let
\[
  S_p(P)=\{j:a_j\ne0,\ j\equiv p\pmod{2}\},\qquad p\in\{0,1\}.
\]
The polynomial is \emph{even-interpolating} or \emph{odd-interpolating} if \(S_0(P)\) or \(S_1(P)\), respectively, is nonempty and contains every integer of the relevant parity between its minimum and maximum.
A polynomial is \emph{even} if only \(S_0(P)\) is nonempty, and \emph{odd} if only \(S_1(P)\) is nonempty.

These are the parity interpolation conventions in~\cite[Section~2]{ZY2026}.

\begin{theorem}[{Zhao and Yan~\cite[Theorems~4 and~5]{ZY2026}}]\label{thm:trichotomy}
The twist polynomial of a binary delta-matroid is even, odd, or both even- and odd-interpolating.
The same statements hold for the partial-dual polynomial of a ribbon graph.
\end{theorem}

\begin{example}[A four-edge bouquet in four equivalent representations]\label{ex:four-edge-integrated}
We now trace one bouquet through its geometric and matrix representations. Let \(B\) be the bouquet with edge set \(E=\{a,b,c,d\}\), signed rotation sequence
\[
  (a,c,-a,d,b,d,c,-b),
\]
where the minus sign records a twisted band. Thus \(a\) and \(b\) are twisted and \(c\) and \(d\) are untwisted. Reading the two occurrences of each label around the vertex disc gives the chord diagram in Figure~\ref{fig:four-edge-representations}. Two chords cross precisely when their endpoints alternate, so the interlacement edges are \(ac\), \(cb\), and \(bd\). Consequently the interlacement graph is the path \(a-c-b-d\), and the signed interlacement graph is the same path with \(a\) and \(b\) marked negative (the positive signs on \(c,d\) are suppressed).

\begin{figure}[H]
  \centering
  \IfFileExists{figure/fg1.pdf}
    {\includegraphics[width=\textwidth,trim=0 330pt 0 0,clip]{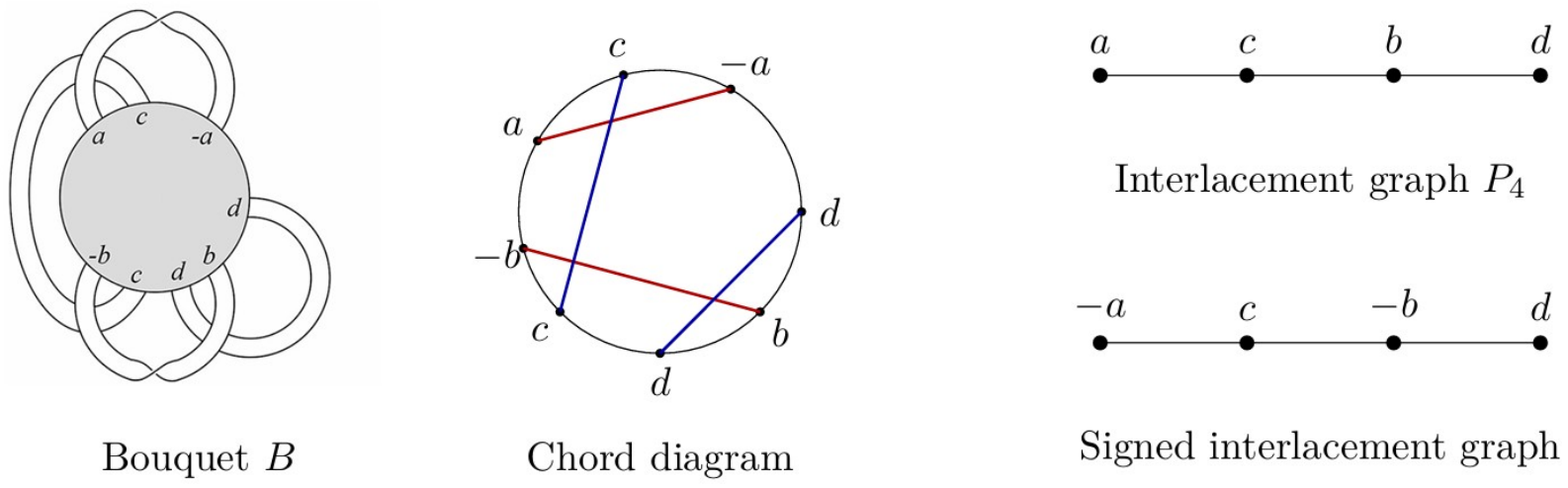}}
    {\fbox{\parbox{0.9\textwidth}{\centering
      The original figure file \texttt{figure/fg1.pdf} was not included
      with the TeX source. Place that file at this path to display the
      bouquet, chord diagram, and interlacement graphs.}}}
  \caption{The bouquet \(B\), its chord diagram, and its interlacement and signed interlacement graphs.}
  \label{fig:four-edge-representations}
\end{figure}

Order \(E\) as \((a,b,c,d)\). The adjacency matrix \(M\) of the interlacement graph records the off-diagonal crossings, while \(D=\operatorname{diag}(1,1,0,0)\) records the twists. Over \(\F_2\), the intersection matrix is \(C=M+D\), namely
\begin{equation}\label{eq:four-edge-C}
 C=\begin{pmatrix}
 1&0&1&0\\
 0&1&1&1\\
 1&1&0&0\\
 0&1&0&0
 \end{pmatrix}.
\end{equation}
The diagonal entries therefore encode the signs in the signed graph, and the off-diagonal entries encode exactly the three edges of \(P_4\). For \(A\subseteq E\), the rank formula \eqref{eq:rank} gives
\[
  \gamma(B^A)=w_C(A)=\rank C[A]+\rank C[A^c].
\]
The sixteen subsets yield the following compact count:
\[
\begin{array}{c|c|c}
 w_C(A)&\text{subsets }A&\text{number}\\ \hline
 2&\{a,b\},\{a,b,c\},\{c,d\},\{d\}&4\\
 3&\{a\},\{b\},\{c\},\{a,b,d\},\{a,d\},\{a,c,d\},\{b,c\},\{b,c,d\}&8\\
 4&\varnothing,\{a,c\},\{b,d\},\{a,b,c,d\}&4
\end{array}
\]
(the rank of the empty matrix is \(0\)). Hence the partial-dual polynomial is
\begin{equation}\label{eq:four-edge-polynomial}
  \partial_{\varepsilon_B}(z)=\partial_{w_{D(B)}}(z)
    =\sum_{A\subseteq E}z^{w_C(A)}
    =4z^2+8z^3+4z^4=4z^2(1+z)^2.
\end{equation}
Its even and odd supports are \(S_0=\{2,4\}\) and \(S_1=\{3\}\), respectively, so both parity supports satisfy the interpolation condition. This calculation makes the correspondence explicit: the rotation sequence determines the chord crossings, the crossings and twists determine \(C\), and the principal-submatrix ranks of \(C\) determine every partial-dual genus and therefore \(\partial_{\varepsilon_B}\).
\end{example}

\section{A parity criterion for symmetric binary matrices}

\subsection{Principal pivot transforms and complementary submatrices}

The \emph{principal pivot transform} \(C*X\) is defined when \(C[X]\) is nonsingular.
It exchanges the input and output coordinates indexed by \(X\) in the relation \(y=Cx\)~\cite[Section~3, Eqs.~(1) and~(2)]{Brijder2013}.
For \(X=\{t\}\) with \(C_{tt}=1\), write the index \(t\) first and set \(C^{(t)}=C*\{t\}\).
The transform is
\begin{equation}\label{eq:pivot}
  C=\begin{pmatrix}1&b^{\mathsf T}\\ b&D\end{pmatrix}
  \quad\longmapsto\quad
  C^{(t)}=\begin{pmatrix}1&b^{\mathsf T}\\ b&D+bb^{\mathsf T}\end{pmatrix}.
\end{equation}
The index labels are retained. The transform fixes the \(t\)th row and column and is an involution.
The principal-submatrix nullity identity gives \(\nu((C*X)[A\triangle X])=\nu(C[A])\)~\cite[Proposition~1]{Brijder2013}.
Since \((A\triangle X)^c=A^c\triangle X\), the two nullities in~\eqref{eq:rank} are preserved together. In particular,
\begin{equation}\label{eq:pivot-width}
  w_{C^{(t)}}(A\triangle\{t\})=w_C(A),\qquad P_{C^{(t)}}=P_C.
\end{equation}
The polynomial invariance also appears directly in~\cite[Theorem~29]{DJY2026}.
If \(C\) is invertible and \(K=C^{-1}\), the complementary principal-submatrix case of the nullity theorem~\cite[Proposition~2]{Brijder2013} gives
\begin{equation}\label{eq:complement}
  \nu(C[A^c])=\nu(K[A]),\qquad
  w_C(A)=n-2|A|+\rank C[A]+\rank K[A].
\end{equation}
The second equality follows from~\eqref{eq:rank} and the first.
If also \(C_{tt}=K_{tt}=1\), the coordinate-exchange rule~\cite[Section~3, Eq.~(2)]{Brijder2013} applied to \(y=Cx\) and \(x=Ky\) gives
\begin{equation}\label{eq:pivot-inverse}
  (C^{(t)})^{-1}=K^{(t)}.
\end{equation}

\subsection{Propagation under single-index pivots}

Single-index pivots on nonzero diagonal entries are local complementations on looped vertices in the matrix terminology of Brijder and Hoogeboom~\cite[Section~2]{BH2012}.
Their inversion result concerns nonsingular matrices with a nonzero diagonal entry in every connected block~\cite[Theorem~3.2]{BH2012}.
Here we first need to reach each index by such pivots while allowing the original matrix to be singular.

\begin{lemma}\label{lem:reach}
Suppose \(H(C)\) is connected and at least one diagonal entry of \(C\) is nonzero.
For every index \(i\), there is a sequence of single-index principal pivot transforms after which the \(i\)th diagonal entry is one. Each transform uses an index whose current diagonal entry is one.
\end{lemma}

\begin{proof}
Let \(U\) be the set of indices whose diagonal entry is zero in every reachable matrix.
Its complement is nonempty by hypothesis.
In any reachable matrix, an index \(t\) with diagonal entry one cannot be adjacent to an index \(u\in U\), since pivoting at \(t\) would set the diagonal entry at \(u\) to one.
Thus every allowed pivot column vanishes on \(U\), and \eqref{eq:pivot} shows that every entry in a column indexed by \(U\) is invariant.

For each \(i\in E\setminus U\), choose a reachable matrix whose diagonal entry at \(i\) is one.
This matrix has no edge from \(i\) to \(U\), so the original matrix has none either.
Connectivity of the original interlacement graph then implies \(U=\varnothing\).
\end{proof}

\begin{lemma}\label{lem:kernel}
If \(P_C\) is even or odd, then for each \(t\) with \(C_{tt}=1\), every vector \(x\in\ker C\) satisfies \(x_t=0\), and \(\ker C^{(t)}=\ker C\) in the original coordinates.
\end{lemma}

\begin{proof}
If \(x\in\ker C\) had \(x_t=1\), replacing \(e_t\) by \(x\) would give another basis, since every other standard basis vector has zero \(t\)th coordinate.
Both \(Cx\) and \(x^{\mathsf T}C\) vanish by symmetry, so the matrix of the form in the new basis is \([0]\oplus C[E\setminus\{t\}]\), with \(t\) first. The change of basis preserves rank.
Hence
\[
  w_C(\{t\})=1+\rank C[E\setminus\{t\}]=1+\rank C
  =1+w_C(\varnothing),
\]
contrary to the common parity of all exponents.
Thus \(x_t=0\).
To see explicitly why the kernel is preserved, write the relation as \(y=Cx\).
A principal pivot transform at \(t\) exchanges the coordinates \(x_t\) and \(y_t\), leaving all other coordinates unchanged.
For \(x\in\ker C\), we have \(y=0\), and the result just proved gives \(x_t=0=y_t\).
Thus this coordinate exchange changes neither \(x\) nor \(y\), so \(C^{(t)}x=0\).
Hence \(\ker C\subseteq\ker C^{(t)}\).
Conversely, \(P_{C^{(t)}}=P_C\) by~\eqref{eq:pivot-width}, and \(C^{(t)}_{tt}=1\).
Applying the same argument to \(C^{(t)}\), and using the involutivity of the pivot, gives
\(\ker C^{(t)}\subseteq\ker C\).
Therefore \(\ker C^{(t)}=\ker C\) in the original coordinates.
\end{proof}

\subsection{Classification}

\begin{theorem}\label{thm:main}
Suppose \(H(C)\) is connected.
Then \(P_C\) is even or odd if and only if \(C\) has zero diagonal or \(C^2=I\).
In the zero-diagonal case, \(P_C\) is even.
If \(C^2=I\), then every exponent in \(P_C\) has the parity of the order of \(C\).
\end{theorem}

\begin{proof}
If \(C\) has zero diagonal, every principal submatrix \(C[A]\) is
alternating, and an alternating matrix over \(\F_2\) has even rank.
Thus every exponent in \(P_C(z)\) is even.
If \(C^2=I\), putting \(K=C\) in~\eqref{eq:complement} gives
\begin{equation}\label{eq:involution-width}
  w_C(A)=n-2\nu(C[A]),
\end{equation}
so each exponent has the parity of \(n\).

Conversely, assume that \(P_C\) is even or odd and \(C\) has a nonzero diagonal entry.
Consider all matrices reachable by the transforms in Lemma~\ref{lem:reach}.
Their polynomials and kernels are identical by~\eqref{eq:pivot-width} and Lemma~\ref{lem:kernel}.
For each index, there is a reachable matrix with diagonal entry one at that index, so the corresponding coordinate vanishes on the common kernel.
Thus the common kernel is zero, and all reachable matrices are invertible.

For any reachable matrix, continue to write \(C\) for the matrix and put \(K=C^{-1}\). The matrix \(K\) is symmetric because \(C\) is symmetric.
Since \(w_C(\varnothing)=n\), the common parity and~\eqref{eq:complement} give
\begin{equation}\label{eq:rank-parity}
  \rank C[A]\equiv\rank K[A]\pmod{2}\qquad(A\subseteq E).
\end{equation}
Taking \(A=\{i\}\) yields \(C_{ii}=K_{ii}\).
Suppose \(C_{tt}=1\).
For \(j\ne t\), write the two principal submatrices explicitly as
\[
  C[\{t,j\}]=
  \begin{pmatrix}1&a\\a&d\end{pmatrix},
  \qquad
  K[\{t,j\}]=
  \begin{pmatrix}1&a'\\a'&d\end{pmatrix},
\]
where \(a=C_{tj}\), \(a'=K_{tj}\), and \(d=C_{jj}=K_{jj}\).
For a matrix of the form
\(\bigl(\begin{smallmatrix}1&u\\u&d\end{smallmatrix}\bigr)\)
over \(\mathbb F_2\), the determinant is \(d+u\).
Its rank is one if the determinant is zero and two if it is one; hence its rank modulo two is \(1+d+u\).
Applying~\eqref{eq:rank-parity} to these two principal submatrices gives
\[
  1+d+a\equiv 1+d+a'\pmod 2,
\]
so \(a=a'\), that is, \(C_{tj}=K_{tj}\).
Thus \(C\) and \(K\) agree in the row and column of every index with diagonal entry one.

Set \(\Delta=C+K\).
At any allowed pivot \(t\), the pivot rows and columns of \(C\) and \(K\) agree, so \eqref{eq:pivot} adds the same correction to both.
Equation~\eqref{eq:pivot-inverse} yields \(C^{(t)}+(C^{(t)})^{-1}=\Delta\), making \(\Delta\) invariant under the allowed transforms.
Its \(i\)th row is zero whenever \(i\) has diagonal entry one in the current matrix.
By Lemma~\ref{lem:reach}, every index can attain this state, so \(\Delta=0\).
Therefore \(C=C^{-1}\), as required.
\end{proof}

\begin{corollary}\label{cor:general}
Let \(C_1,\ldots,C_s\) be the principal blocks of \(C\) induced by the connected components of \(H(C)\).
Then \(P_C\) is even or odd if and only if every \(C_i\) with a nonzero diagonal entry satisfies \(C_i^2=I\).
When this condition holds, let \(m\) be the sum of the orders of these blocks.
Then \(P_C\) is even if \(m\) is even and odd if \(m\) is odd.
If any block with a nonzero diagonal entry fails the condition, then \(P_C\) is both even- and odd-interpolating.
\end{corollary}

\begin{proof}
A simultaneous row and column permutation puts \(C\) in the form \(\bigoplus_{i=1}^s C_i\).
A principal submatrix of \(C\) is nonsingular exactly when its restriction to every block is nonsingular. Thus the feasible sets of \(D(C)\) are unions of feasible sets from the \(D(C_i)\), so \(D(C)\) is their direct sum.
Multiplicativity of the twist polynomial under direct sums~\cite[Proposition~7(3)]{YJTwist2022} gives
\begin{equation}\label{eq:directsum}
  P_C(z)=\prod_{i=1}^s P_{C_i}(z).
\end{equation}
The factors are nonzero and have nonnegative coefficients.
If a factor has exponents of both parities, any choice of a nonzero term from each of the other factors gives terms of both parities in the product.
It follows that the exponents in the product have a single parity precisely when the exponents in each factor have a single parity.
Theorem~\ref{thm:main} then gives the stated condition and parity rule.
Theorem~\ref{thm:trichotomy} gives both interpolation properties when both parities occur.
For the empty matrix, the empty product is \(1\) and \(m=0\).
\end{proof}

\subsection{Examples illustrating the criterion}

\begin{example}\label{ex:mixed-parity}
Recall the four-edge bouquet in Example~\ref{ex:four-edge-integrated}.
Its intersection matrix is given in~\eqref{eq:four-edge-C}.
A direct computation over \(\F_2\) gives
\[
  C^2=
  \begin{pmatrix}
    0&1&1&0\\
    1&1&1&1\\
    1&1&0&1\\
    0&1&1&1
  \end{pmatrix}
  \ne I_4.
\]
Since \(H(C)\) is connected and \(C\) has a nonzero diagonal entry,
Theorem~\ref{thm:main} implies that \(P_C\) is neither even nor odd.
Thus both parities occur. By Theorem~\ref{thm:trichotomy}, both parity
supports are interpolating. Indeed,~\eqref{eq:four-edge-polynomial} gives
\[
  P_C(z)=4z^2+8z^3+4z^4.
\]
\end{example}

\begin{example}\label{ex:involution}
Consider the bouquet represented by the cyclic double-occurrence word
\(12342134\), with edges \(1\) and \(2\) twisted and edges \(3\) and \(4\)
untwisted. Its intersection matrix is
\[
  C_b=
  \begin{pmatrix}
    1&0&1&1\\
    0&1&1&1\\
    1&1&0&1\\
    1&1&1&0
  \end{pmatrix}.
\]

Direct multiplication over $\mathbb{F}_2$ gives
$C_b^2=I_4$. Since $H(C_b)$ is connected, the last
assertion of Theorem~\ref{thm:main} implies that every
exponent of $P_{C_b}(z)$ has the parity of the order
of $C_b$, which is four. Hence $P_{C_b}(z)$ is even.

More precisely, the principal submatrices of nullity one
are those indexed by $\{3\}$, $\{4\}$, and their
complements; all other principal submatrices are
nonsingular. Therefore
\[
P_{C_b}(z)=4z^2+12z^4.
\]
\end{example}

\section{Classification for binary delta-matroids}

\subsection{The main theorem}

We first prove the following result for binary delta-matroids, which
determines which of the three alternatives in
Theorem~\ref{thm:trichotomy} occurs.

\begin{theorem}\label{thm:binary}
Let \(D\) be a binary delta-matroid on \(E\), and choose any
symmetric binary matrix representation
\[
  D=D(C)*S.
\]
Let \(E_1,\ldots,E_s\) be the vertex sets of the connected
components of \(H(C)\), and put \(C_i=C[E_i]\). Then the twist
polynomial \(\partial_{w_D}(z)\) has exponents of a single parity
if and only if every \(C_i\) with at least one nonzero diagonal
entry satisfies
\[
  C_i^2=I_{|E_i|}.
\]
If this condition holds, let
\[
  m=\sum_{i:\,\operatorname{diag}(C_i)\text{ is nonzero}}|E_i|.
\]
Then \(\partial_{w_D}(z)\) is even when \(m\) is even and odd when
\(m\) is odd. If the condition fails for at least one such block,
then \(\partial_{w_D}(z)\) is both even- and odd-interpolating.
\end{theorem}

\begin{proof}
By the representation identity~\eqref{eq:representation-polynomial},
\[
  \partial_{w_D}(z)=P_C(z).
\]
The matrix block classification in Corollary~\ref{cor:general}
therefore gives the necessary and sufficient condition and the
parity of the exponents. If the condition fails, both parities
occur; Theorem~\ref{thm:trichotomy} then implies that both parity
supports are interpolating.
\end{proof}

The theorem is valid for every chosen representation \(D=D(C)*S\).
In particular, if \(D\) has more than one such representation,
the truth value of the matrix condition is independent of the
choice: it is equivalent to the representation-independent
property that \(\partial_{w_D}(z)\) has exponents of a single parity.
For a normal binary delta-matroid, the representing matrix is
uniquely determined once the ground-set labels are fixed.

Using the relation between ribbon graphs and delta-matroids,
Theorem~\ref{thm:binary} specializes to ribbon graphs as follows.

\begin{corollary}\label{cor:ribbon-graph}
Let \(G\) be a ribbon graph, and choose any symmetric binary matrix
representation
\[
  D(G)=D(C)*S.
\]
Let \(E_1,\ldots,E_s\) be the vertex sets of the connected components
of \(H(C)\), and put \(C_i=C[E_i]\). Then the partial-dual polynomial
\(\partial_{\varepsilon_G}(z)\) has exponents of a single parity if and only if
every \(C_i\) with at least one nonzero diagonal entry satisfies
\[
  C_i^2=I_{|E_i|}.
\]
If this condition holds, then \(\partial_{\varepsilon_G}(z)\) is even when
\[
  m=\sum_{i:\,\operatorname{diag}(C_i)\text{ is nonzero}}|E_i|
\]
is even and odd when \(m\) is odd. Otherwise, \(\partial_{\varepsilon_G}(z)\) is both
even- and odd-interpolating.
\end{corollary}

\begin{proof}
Every ribbon-graphic delta-matroid is binary. By
\(\partial_{\varepsilon_G}(z)=\partial_{w_{D(G)}}(z)\), the conclusion follows
immediately from Theorem~\ref{thm:binary} applied to \(D(G)\).
\end{proof}

Next, we introduce an algorithm to classify the twist polynomial of binary delta-matroid by Theorem~\ref{thm:binary}.

\begin{breakablealgorithm}

\captionof{algorithm}{Parity classification from an explicit feasible-set family}
\label{alg:explicit-classification}

\vspace{-0.5\baselineskip}
\noindent\rule{\linewidth}{0.4pt}

\begin{algorithmic}[1]

\Require An explicit feasible-set family $\mathcal F$ of a
binary delta-matroid $D=(E,\mathcal F)$, where
$E=\{e_1,\ldots,e_n\}$.
\Ensure $\mathrm{Even}$, $\mathrm{Odd}$, or
$\mathrm{Both\ even\text{-} and\ odd\text{-}interpolating}$.

\State Choose any $S\in\mathcal F$.

\Comment{Recover the symmetric binary matrix}
\For{$i=1,\ldots,n$}
    \State $c_{ii}\gets
    \mathbf{1}_{\{S\triangle\{e_i\}\in\mathcal F\}}$
\EndFor

\For{$i=1,\ldots,n-1$}
    \For{$j=i+1,\ldots,n$}
        \State $p_{ij}\gets
        \mathbf{1}_{\{S\triangle\{e_i,e_j\}\in\mathcal F\}}$
        \State $c_{ij}\gets p_{ij}+c_{ii}c_{jj}$
        \State $c_{ji}\gets c_{ij}$
    \EndFor
\EndFor

\Comment{Classify the twist polynomial}
\State Construct the off-diagonal graph $H(C)$.
\State Compute its connected components
       $E_1,\ldots,E_s$.
\State $m\gets 0$.

\For{$i=1,\ldots,s$}
    \State $C_i\gets C[E_i]$.
    \If{$\operatorname{diag}(C_i)=\boldsymbol{0}$}
        \State \textbf{continue}
    \EndIf

    \If{$C_i^2\ne I_{|E_i|}$}
        \State \Return Both even- and odd-interpolating
    \EndIf

    \State $m\gets m+|E_i|$
\EndFor

\If{$m\equiv 0\pmod 2$}
    \State \Return Even
\Else
    \State \Return Odd
\EndIf

\end{algorithmic}
\end{breakablealgorithm}

\subsection{All-twisted matrices}

The next corollary specializes the matrix criterion to representations
whose diagonal entries are all one.

\begin{corollary}\label{cor:alltwisted}
Suppose all diagonal entries of \(C\) are one, let \(M=C+I\) be
the adjacency matrix of \(H(C)\), and let \(D=D(C)*S\) be any
binary delta-matroid represented by \(C\).
Then \(\partial_{w_D}(z)\) is even or odd if and only if \(M^2=0\),
in which case its exponents have the parity of \(n\).
The condition \(M^2=0\) is equivalent to requiring that every
vertex degree and the number of common neighbors of every pair
of distinct vertices are even.
\end{corollary}

\begin{proof}
Corollary~\ref{cor:general} gives the criterion \(C^2=I\), and \((I+M)^2=I+M^2\) over \(\F_2\).
The diagonal entries of \(M^2\) record the degrees modulo two, and the off-diagonal entries record the numbers of common neighbors modulo two.
\end{proof}

\subsection{Applications and special families}

If a bouquet has no interlacing edges, its intersection matrix is diagonal.
If \(k\) of its \(n\) edges are twisted, then
\begin{equation}\label{eq:diagonal}
  P_C(z)=2^n z^k.
\end{equation}
Indeed, each diagonal entry contributes a factor \(2\) when it is zero
and a factor \(2z\) when it is one
\cite[Proposition~18]{DJY2026}.

We next consider an all-twisted bouquet whose interlacement graph is the
complete bipartite graph \(K_{p,q}\), where \(p,q\geq1\) and \(n=p+q\).
The word
\[
  x_1\cdots x_p\,y_1\cdots y_q\,x_p\cdots x_1\,y_q\cdots y_1
\]
realizes \(K_{p,q}\) as an interlacement graph.

\begin{proposition}\label{prop:Kpq}
For such a bouquet,
\begin{equation}\label{eq:Kpq}
  P_C(z)=
  \begin{cases}
    2^{n-2}z^{n-2}+3\cdot2^{n-2}z^n,
      &\text{if \(p\) and \(q\) are both even},\\
    2^{n-1}(z^{n-1}+z^n),
      &\text{if at least one of \(p,q\) is odd}.
  \end{cases}
\end{equation}
\end{proposition}

\begin{proof}
Let \(A\) select \(i\) and \(j\) vertices from the two parts, and let
\(J_{i,j}\) denote the \(i\)-by-\(j\) all-ones matrix. Then
\[
  C[A]=
  \begin{pmatrix}
    I_i&J_{i,j}\\
    J_{j,i}&I_j
  \end{pmatrix}.
\]
For \(i,j>0\), eliminating the block \(I_i\) leaves the Schur
complement \(I_j+(i\bmod 2)J_{j,j}\), whose nullity is one exactly when
\(i\) and \(j\) are both odd. If \(i=0\) or \(j=0\), \(C[A]\) is an
identity matrix, so the same formula holds:
\[
  \nu(C[A])=\mathbf 1_{\{i,j\text{ both odd}\}}.
\]
Applying the same argument to \(A^c\), we obtain
\[
  \nu(C[A^c])=\mathbf 1_{\{p-i,q-j\text{ both odd}\}}.
\]
Thus~\eqref{eq:rank} gives
\[
  w_C(A)=n-\mathbf 1_{\{i,j\text{ both odd}\}}
           -\mathbf 1_{\{p-i,q-j\text{ both odd}\}}.
\]
Each of the four parity pairs for \((i,j)\) occurs for \(2^{n-2}\)
subsets. If \(p\) and \(q\) are both even, the two indicators are
simultaneously one exactly when \(i\) and \(j\) are odd. Otherwise,
their sum is one for exactly half of all subsets and zero for the
other half. Counting the subsets proves~\eqref{eq:Kpq}.
\end{proof}

Thus this family has a single parity precisely when both part sizes
are even, in agreement with the parity criterion.

\begin{proposition}\label{prop:order-six}
Suppose that \(C\) has order six and all its diagonal entries are one,
and let \(M=C+I_6\) be the adjacency matrix of its interlacement graph.
Then \(P_C\) is even if and only if the interlacement graph is
isomorphic to one of
\[
  6K_1,\qquad C_4\sqcup 2K_1,\qquad K_{2,4},\qquad K_{2,2,2}.
\]
These four types account for
\[
  1+\binom64\cdot3+\binom62+
  \frac{6!}{(2!)^3\,3!}=76
\]
labeled matrices, and each type is realizable by a bouquet.
\end{proposition}

\begin{proof}
By Corollary~\ref{cor:alltwisted}, \(P_C\) is even if and only if
\(M^2=0\). This condition is equivalent to every vertex degree and
every common-neighbor count being even. The matrix \(M\) is
alternating, so its rank is even; also,
\(\operatorname{im}M\subseteq\ker M\), so its rank is at most three.
Thus its rank is zero or two. Rank zero gives \(6K_1\). In rank two,
the adjacency-rank decomposition theorem of Buchanan, Purcell, and
Rombach implies that the nonisolated part is complete bipartite or
complete tripartite
\cite[Proposition~10 and Section~4.2]{BPR2022}. In the bipartite case,
even degrees force both part sizes to be even. In the tripartite case,
the even common-neighbor counts force all three part sizes to be even.
With six vertices, these possibilities give the other three graphs
listed in the statement. Conversely, each of the four listed graphs has
even vertex degrees and even common-neighbor counts, so \(M^2=0\).

The four types contribute \(1\), \(45\), \(15\), and \(15\) labeled
graphs, respectively. Their realizability follows from the standard
double-occurrence-word construction for complete multipartite graphs:
list the labels part by part, then repeat the parts in the same order
while reversing the order within each part; isolated vertices are
represented by consecutive occurrences.
\end{proof}

Finally, parity-wise interpolation does not imply that the full
support is consecutive. Chen and Chen give families of partial-dual
polynomials with both parities and gaps in the full support
~\cite[Section~3]{CC2022}.

\section*{Acknowledgements}

This work was supported by the National Natural Science Foundation of China (grant no. 12471326).

\end{document}